\documentclass[11pt]{amsart}
\usepackage{amsmath,amssymb,mathrsfs,hyperref}
\usepackage[alphabetic,initials]{amsrefs}
\newtheorem{theorem}{Theorem}[section]
\newtheorem{lemma}[theorem]{Lemma}
\theoremstyle{definition}
\newtheorem{remark}[theorem]{Remark}
\newtheorem*{acknowledgement}{Acknowledgement}
\begin{document}
\title[Moser--Trudinger--Onofri inequality]{Proof of a Moser--Trudinger--Onofri inequality for submanifolds using optimal transport}
\author{Ping-Hung Lee}
\address{Columbia University \\ 2990 Broadway \\ New York NY 10027 \\ USA}
\email{pl2975@columbia.edu}
\begin{abstract}
We give a proof of a Moser--Trudinger--Onofri inequality for Euclidean submanifolds, via the optimal transport technique. The coefficient for the gradient term in our inequality is sharp.
\end{abstract}
\maketitle
\section{Introduction}
For a domain $\Omega\subset\mathbb R^n$ with $n\ge2$ and $u\in W^{1,p}_0(\Omega)$, the Sobolev inequality $\|u\|_{L^{p^*}(\Omega)}\le C_p\|\nabla u\|_{L^p(\Omega)}$ holds when $p\in[1,n)$ but not when $p=n$. It is therefore natural to seek other lower bounds on $\|\nabla u\|_{L^n(\Omega)}$. In light of this, Trudinger \cite{Tru67} showed that for any bounded domain $\Omega$ in $\mathbb R^n$,
\begin{equation}
\label{equation:moser-trudinger}
\int_\Omega\exp\left(\alpha_n\Bigl(\frac {|u|}{\|\nabla u\|_{L^n(\Omega)}}\Bigr)^{\frac n{n-1}}\right)dx\le K_{n,\Omega}\quad\text{for }u\in W^{1,n}_0(\Omega),
\end{equation}
for some constants $\alpha_n,K_{n,\Omega}>0$. However, the constants he obtained are non-sharp. Later, Moser \cite{Mos71} proved \eqref{equation:moser-trudinger} for $\alpha_n=n|S^{n-1}|^{\frac1{n-1}}$ and showed that this constant is sharp. If $\Omega$ is instead the unit sphere $S^2$ and $n=2$, Moser also proved \eqref{equation:moser-trudinger} under the natural assumption $\int_\Omega u\,dx=0$. More generally, when $\Omega$ is any closed Riemannian manifold and $\int_\Omega u\,dx=0$, Fontana \cite{Fon93} proved \eqref{equation:moser-trudinger} for the same sharp constant $\alpha_n$.

An inequality closely related to \eqref{equation:moser-trudinger} is
\begin{equation}
\label{equation:onofri}\log\int_\Omega e^u\,dx\le\beta_n\int_\Omega|\nabla u|^n\,dx+C_{n,\Omega},
\end{equation}
where $\beta_n,C_{n,\Omega}>0$ are suitable constants. In fact, whenever $u$ satisfies \eqref{equation:moser-trudinger}, $u$ also satisfies \eqref{equation:onofri} for $\beta_n=\frac1n(\frac{n-1}{n\alpha_n})^{n-1}$, by Young's inequality 
\[
u\le\alpha_n\Bigl(\frac{|u|}{\|\nabla u\|_{L^n(\Omega)}}\Bigr)^{\frac n{n-1}}+\frac1n\Bigl(\frac{n-1}{n\alpha_n}\Bigr)^{n-1}\|\nabla u\|_{L^n(\Omega)}^n.
\]
The aforementioned results on \eqref{equation:moser-trudinger} therefore have their counterparts with $\beta_n=\frac{(n-1)^{n-1}}{n^{2n}|B^n|}$. This constant turns out to be sharp for \eqref{equation:onofri}. On the other hand, the constant $C_{n,\Omega}$ obtained in this way is non-sharp, in general. When $\Omega=S^2$ and $\int_\Omega u\,dx=0$, Onofri \cite{Ono82} showed that $C_{n,\Omega}=\log(4\pi)$ is the sharp constant for \eqref{equation:onofri}. Thus, an inequality of the form \eqref{equation:onofri} is referred to as the Moser--Trudinger--Onofri inequality. For more discussions on its various proofs, the reader is referred to \cites{DEJ15, BCM25}.

Optimal transport is a powerful tool that can be used to prove inequalities of the form \eqref{equation:onofri}. This direction was carried out by Agueh, Boroushaki, and Ghoussoub \cite{ABG17} when $\Omega=S^n$ and $\int_\Omega u\,dx=0$ (see also \cite{DEJ15}*{\S~4}). Their proof builds on earlier work of Cordero-Erausquin, Nazaret, and Villani \cite{CENV04} on sharp Sobolev inequalities in Euclidean spaces. These results all rely on foundational studies of optimal transport by Brenier \cite{Bre91} and McCann \cite{McC01}. 

The optimal transport approach is also useful for proving geometric inequalities on submanifolds. Castillon \cite{Cas10} showed a non-sharp isoperimetric inequality for Euclidean submanifolds using optimal transport. Later, Brendle and Eichmair \cites{BE23, Bre21} redesigned the optimal transport problem in the argument, thereby proving a sharp isoperimetric inequality for Euclidean submanifolds of codimension $1$ or $2$. Subsequently, Wang \cite{Wan24} obtained similar results for submanifolds of other spaces with suitable lower curvature bounds. For $L^p$-Sobolev inequalities on Euclidean submanifolds with $p\in(1,n)$, there are also results using similar ideas. Balogh, Krist{\'a}ly, and Mester \cite{BKM26} first obtained a non-sharp version of such inequalities. The proof was then improved by Xu and Zhu \cite{XZ26} using a two-kernel comparison to establish the sharp version when $p\in[2,n)$.

In this paper, we prove an inequality in the spirit of \eqref{equation:onofri}.
\begin{theorem}
\label{theorem:main}
Let $n\ge2$ and $m\ge1$ be integers. Let $\Sigma\subset\mathbb R^{n+m}$ be a compact, embedded $n$-dimensional submanifold, possibly with boundary $\partial\Sigma$. Then, there exists a constant $c_{n,m}>0$ depending only on $n,m$ such that 
\begin{align*}
\log\int_\Sigma e^u\,dx&\le\frac{(n-1)^{n-1}}{n^{2n}|B^n|}\int_\Sigma|\nabla^\Sigma u|^n\,dx\\&+\frac n{n-1}\log\Bigl(|\partial\Sigma|+\int_\Sigma e^{\frac{n-1}nu}|H|\,dx\Bigr)+c_{n,m},
\end{align*}
for all $u\in C^\infty_0(\Sigma)$. Here, $H$ denotes the mean curvature vector of $\Sigma$ and $B^n$ denotes the unit ball in $\mathbb R^n$.
\end{theorem}
\begin{remark}
The constant $\frac{(n-1)^{n-1}}{n^{2n}|B^n|}$ is sharp. To see this, it suffices to consider the case $\Sigma=B^n$. In this case, taking test functions
\[
u_\rho(z)=n\log\frac{\rho+1}{\rho+|z|^{\frac n{n-1}}}\quad\text{on }z\in B^n
\]
and letting $\rho\to0^+$, we see that this constant indeed cannot be decreased.
\end{remark}
Three main ingredients of the proof are as follows. First, \cite{ABG17} introduces a natural density $g(z)$ of the target measure in the optimal transport approach to proving inequalities of the form \eqref{equation:onofri}. Second, \cites{BE23, Wan24} provide a scheme to extend the above approach to higher codimension cases. Third, \cite{XZ26} introduces two kernels $G$ and $K$ that are crucial in obtaining our sharp constant.

In the paper, we present the two kernels in Section~\ref{section:kernel}. Then, we set up the optimal transport problem and complete the proof of the Theorem~\ref{theorem:main} in Section~\ref{section:proof}.

\begin{acknowledgement}
The author is grateful to his advisor, \mbox{Simon Brendle}, for invaluable guidance and constant encouragement.
\end{acknowledgement}

\section{Two kernel functions in $\mathbb R^{n+m}$}
\label{section:kernel}
The following discussion summarizes the key ingredients in \cite{XZ26}*{\S~2.2}. We have changed some notations; notably, $K$ is modified by a multiplicative constant. Since our case corresponds to the critical case in that paper, we also need to adapt some results (e.g., Lemma~\ref{lemma:M}).

Throughout the section, $V$ denotes an $n$-dimensional vector subspace of $\mathbb R^{n+m}$. We use $x,y,z,v$ to denote points in $\Sigma,\mathbb R^{n+m},V,V^\perp$, respectively. Let $g:V\to(0,\infty)$ denote the function
\[
g(z)=\frac1{|B^n|(1+|z|^{\frac n{n-1}})^n}.
\]
Note that $g(z)\operatorname{vol}_V$ is a probability measure on $V$, i.e., $\int_Vg(z)\,dz=1$.

Since $s\mapsto\exp(-s^{\frac n{2(n-1)}})$ is a completely monotone function in $s\ge0$, Bernstein's theorem \cite{SSV12}*{Theorem~1.4} gives a measure $\sigma_1$ on $[0,\infty)$ depending on $n$ such that 
\[
\exp\Bigl(-s^{\frac n{2(n-1)}}\Bigr)=\int_0^\infty e^{-st}\,d\sigma_1(t)\quad\text{for all }s>0.
\]
Moreover, $\sigma_1$ is a probability measure on $[0,\infty)$ because $\exp(-s^{\frac n{2(n-1)}})=1$ at $s=0$. For $\lambda>0$, let $\sigma_\lambda$ denote the dilation of $\sigma_1$ given by $d\sigma_\lambda(t)=d\sigma_1(\lambda^{-\frac{2(n-1)}n}t)$ and define
\begin{equation}
\label{equation:L}L_\lambda(y)=\pi^{-\frac m2}\int_0^\infty t^{\frac m2}e^{-t|y|^2}\,d\sigma_\lambda(t).
\end{equation}
By direct computation,
\begin{equation}
\label{equation:L.integral}
\int_{V^\perp}\int_0^\infty\lambda^{p-1}e^{-s\lambda}L_\lambda(z+v)\,d\lambda dv=\Gamma(p)(|z|^{\frac n{n-1}}+s)^{-p}
\end{equation}
for $z\in V$, $s>-|z|^{\frac n{n-1}}$, and $p>-1$. Define 
\begin{align*}
G(y)&=\frac1{|B^n|\Gamma(n)}\int_0^\infty\lambda^{n-1}e^{-\lambda}L_\lambda(y)\,d\lambda,\\K(y)&=\frac{n-1}{|B^n|^{\frac{n-1}n}\Gamma(n)}\int_0^\infty\lambda^{n-2}e^{-\lambda}L_\lambda(y)\,d\lambda
\end{align*}
for $y\in\mathbb R^{n+m}\setminus\{0\}$. Both $G$ and $K$ are radially symmetric and decreasing function in $|y|$ because $L_\lambda(y)$ is by \eqref{equation:L}. Denote 
\[
\mathsf M^G_R=\int_{B_R}G(y)\,dy,\quad\mathsf M^K_R=\int_{B_R}K(y)\,dy.
\]
By \eqref{equation:L.integral}, for $z\in V$,
\begin{equation}
\label{equation:g.k.integral}\int_{V^\perp}G(z+v)\,dv=g(z),\quad\int_{V^\perp}K(z+v)\,dv=g(z)^{\frac{n-1}n}.
\end{equation}
Given a function $h:V^\perp\to\mathbb R$, we let $g_h,k_h:V\to\mathbb R$ denote the functions
\[
g_h(z)=\int_{V^\perp}G(z+v)h(v)\,dv,\quad k_h(z)=\int_{V^\perp}K(z+v)h(v)\,dv.
\]
In particular, if $h\equiv1$, then $g_h(z)=g(z)$ and $k_h(z)=g(z)^{\frac{n-1}n}$.
\begin{lemma}[c.f.\@ \cite{XZ26}*{Lemma~2.4}]
For any measurable $h:V^\perp\to[0,1]$ and $z\in V$ satisfying $g_h(z)>0$,
\begin{equation}
\label{equation:gh-g}ng_h(z)^{-1/n}-(n-1)g(z)^{-\frac1n}\ge g_h(z)^{-1}k_h(z);
\end{equation}
the equality holds if and only if $h\equiv1$ $\operatorname{vol}_{V^\perp}$-a.e.
\end{lemma}
\begin{proof}
For any $s\ge0$ and $y\in\mathbb R^{n+m}\setminus\{0\}$,
\[
\frac{K(y)}{n-1}-sG(y)=\frac1{|B^n|\Gamma(n)}\int_0^\infty\Bigl(|B^n|^{\frac1n}-s\lambda\Bigr)\lambda^{n-2}e^{-\lambda}L_\lambda(y)\,d\lambda.
\]
Since $0\le h\le1$ and since
\[
|B^n|^{\frac1n}-s\lambda\le|B^n|^{\frac1n}e^{-|B^n|^{-\frac1n}s\lambda}
\]
with the right-hand side being always positive, we have
\[
\frac{k_h(z)}{n-1}-sg_h(z)\le\frac1{|B^n|^{\frac{n-1}n}\Gamma(n)}\int_{V^\perp}\int_0^\infty\lambda^{n-2}e^{-(|B^n|^{-\frac1n}s+1)\lambda}L_\lambda(z+v)\,d\lambda dv.
\]
By \eqref{equation:L.integral}, 
\[
\frac{k_h(z)}{n-1}-sg_h(z)\le\frac1{n-1}\left(s+g(z)^{-\frac1n}\right)^{1-n}.
\]
Taking $s=g_h(z)^{-\frac1n}-g(z)^{-\frac1n}\ge0$, we obtain
\[
k_h(z)-(n-1)(g_h(z)^{-\frac1n}-g(z)^{-\frac1n})g_h(z)\le g_h(z)^{\frac{n-1}n}.
\]
Dividing both sides by $g_h(z)$, we obtain \eqref{equation:gh-g}; it is straightforward to check that the equality holds if and only if $h\equiv1$ a.e.
\end{proof}
\begin{lemma}[c.f.\@ \cite{XZ26}*{(3.3)}]
\label{lemma:M}
As $R\to\infty$,
\[
\mathsf M^G_R\nearrow1,\quad\mathsf M^K_R=(n-1)|B^n|^{\frac1n}\log(R^{\frac n{n-1}}+1)+O_{n,m}(1).
\]
\end{lemma}
\begin{proof}
Integrating the two identities in \eqref{equation:g.k.integral} over $z$ shows that $\mathsf M^G_R\nearrow1$ and 
\begin{align*}
\int_{D_R}K(y)\,dy&=n|B^n|^{\frac1n}\int_0^R\frac{r^{n-1}}{(1+r^{\frac n{n-1}})^{n-1}}\,dr\\&=(n-1)|B^n|^{\frac1n}\log(R^{\frac n{n-1}}+1)-O_n(1),
\end{align*}
where $D_R=\{(z,v)\in V\times V^\perp:|z|<R\}\subset\mathbb R^{n+m}$ and $O_n(1)$ denotes a term that is bounded over all $R>0$ for each fixed $n$. It therefore remains to show that $\int_{z\in V,\,|z|<R}I(z)\,dz=\int_{D_R\setminus B_R}K(y)\,dy=O_{n,m}(1)$, where
\[
I(z)=\int_{v\in V^\perp,\,|z+v|\ge R}K(z+v)\,dv.
\]
Indeed, given any $z\in V\setminus\{0\}$, we have 
\[
I(z)\le\int_{v\in V^\perp,|z+v|\ge R}K\Bigl(\frac{R}{\sqrt2}\frac{z}{|z|}+\frac v{\sqrt2}\Bigr)\,dv
\]
since $K$ is radially decreasing and $|z|^2+|v|^2\ge\frac{R^2+|v|^2}2$ for $|v|\ge\sqrt{R^2-|z|^2}$. Then, by a change of variables, 
\begin{align*}
I(z)&\le2^{\frac{m}2}\int_{v\in V^\perp}K\Bigl(\frac{R}{\sqrt2}\frac{z}{|z|}+v\Bigr)\,dv=\frac{2^{\frac m2}}{|B^n|^{\frac{n-1}n}\Bigl(1+2^{\frac{-n}{2(n-1)}}R^{\frac n{n-1}}\Bigr)^{n-1}}.
\end{align*}
We therefore conclude that $\int_{z\in V,\,|z|<R}I(z)\,dz=O_{n,m}(1)$, as desired.
\end{proof}
\section{Proof of Theorem~\ref{theorem:main}}
\label{section:proof}
Let $u\in C^\infty_0(\Sigma)$ and let $R>0$ denote a constant to be assigned. Denote
\[
\mathsf M_\Sigma=\int_\Sigma e^{u(x)}\,dx.
\]
\subsection{Properties of optimal transport}
Let $\mu$ and $\nu$ be the probability measures on $\Sigma$ and $B_R\subset\mathbb R^{n+m}$ defined by
\[
\mu=\frac1{\mathsf M_\Sigma}e^{u(x)}\operatorname{vol}_\Sigma,\quad\nu=\frac1{\mathsf M^G_R}G(z)\operatorname{vol}_{\mathbb R^{n+m}}\Bigr|_{B_R},
\]
respectively. Let $p_{T^\perp\Sigma}:T^\perp\Sigma\to\Sigma$ denote the canonical projection. By \cite{XZ26}*{Proposition~2.1} (see also \cite{Wan24}*{Theorem~1.1} and \cite{BK26}), there exist
\begin{itemize}
\item a measurable subset $\mathcal A\subset T^\perp\Sigma$ with $\mu(p_{T^\perp\Sigma}(\mathcal A))=\mu(\Sigma)=1$
\item a semi-convex function $\varphi:\Sigma\to\mathbb R$ that is twice differentiable in the Alexandrov sense on $p_{T^\perp\Sigma}(\mathcal A)$
\end{itemize}
such that
\begin{itemize}
\item $\Phi(x,v)=\nabla^\Sigma\varphi(x)+v$ is an injection from $\mathcal A$ to $B_R$ that satisfies 
\begin{equation}
\label{equation:pythagorean}
|\nabla^\Sigma\varphi(x)|^2+|v|^2=|\Phi(x,v)|^2\le R^2\quad\text{for }(x,v)\in\mathcal A
\end{equation}
and $\nu(\Phi(A))=1$,
\item $Q_{x,v}:=D^2_\Sigma\varphi(x)-\langle A(x),v\rangle$ is positive semi-definite and satisfies
\begin{equation}
\label{equation:detQ}
0\le\det Q_{x,v}\le\Bigl(\frac{\Delta^\Sigma_{\rm ac}\varphi(x)-\langle H(x),v\rangle}n\Bigr)^n\quad\text{for }(x,v)\in\mathcal A,
\end{equation}
\item we have the Monge--Amp\`{e}re equation
\begin{equation}
\label{equation:monge-ampere}
e^{u(x)}=\frac{\mathsf M_\Sigma}{\mathsf M^G_R}\int_{\mathcal A_x}G(\Phi(x,v))\det Q_{x,v}\,dv\quad\text{for }x\in p_{T^\perp\Sigma}(\mathcal A),
\end{equation}
where $\mathcal A_x=\mathcal A\cap T^\perp_x\Sigma$,
\item we have the change of variables formula
\begin{equation}
\label{equation:change.of.variables}
\int_\Sigma\int_{\mathcal A_x}\ell(\Phi(x,v))\det Q_{x,v}\,dvdx=\int_{B_R}\ell(y)\,dy
\end{equation}
for every non-negative measurable function $\ell$ on $B_R\subset\mathbb R^{n+m}$,
\item $\Delta^\Sigma_{\rm ac}\varphi\le\Delta^\Sigma_{\mathcal D}\varphi$ in the sense of distributions.
\end{itemize}

By \eqref{equation:pythagorean}, \eqref{equation:detQ}, and \eqref{equation:monge-ampere}, the function $h_x:T_x^\perp\Sigma\to\mathbb R$ given by
\[
v\mapsto
\begin{cases}
\Bigl(\frac{\Delta^\Sigma_{\rm ac}\varphi(x)+R|H|}n\Bigr)^{-n}\det Q_{x,v},&v\in\mathcal A_x,\\0,&v\in T^\perp_x\Sigma\setminus\mathcal A_x
\end{cases}
\]
is well-defined and satisfies $0\le h_x\le1$. Now, \eqref{equation:monge-ampere} can be rewritten as
\begin{equation}
\label{equation:eu}e^{u(x)}=\frac{\mathsf M_\Sigma}{\mathsf M^G_R}\Bigl(\frac{\Delta^\Sigma_{\rm ac}\varphi(x)+R|H|}n\Bigr)^ng_{h_x}(\nabla^\Sigma\varphi(x))
\end{equation}
for $x\in p_{T^\perp\Sigma}(\mathcal A)$. In particular, $g_{h_x}(\nabla^\Sigma\varphi(x))>0$ for $\operatorname{vol}_\Sigma$-a.e.\@ $x\in\Sigma$.
\subsection{Estimates using optimal transport}
Denote
\[
\lambda=\Bigl(\frac{\mathsf M^G_R}{\mathsf M_\Sigma}\Bigr)^{\frac1n}
\]
for convenience. For any $\eta\in C^\infty_c(\Sigma,[0,1])$,
\begin{align*}
\int_\Sigma\eta e^{\frac{n-1}nu}\Delta^\Sigma_{\rm ac}\varphi\,dx&\le-\int_\Sigma e^{\frac{n-1}nu}\langle\nabla^\Sigma\eta,\nabla^\Sigma\varphi\rangle\,dx\\&-\int_\Sigma\frac{n-1}n\eta e^{\frac{n-1}nu}\langle\nabla^\Sigma u,\nabla^\Sigma\varphi\rangle\,dx
\end{align*}
by $\Delta^\Sigma_{\rm ac}\varphi\le\Delta^\Sigma_{\mathcal D}\varphi$. Since $\lvert\langle\nabla^\Sigma\eta,\nabla^\Sigma\varphi\rangle\rvert\le R\lvert\nabla^\Sigma\eta\rvert$ a.e.,
\[
\int_\Sigma e^{\frac{n-1}nu}\Delta^\Sigma_{\rm ac}\varphi\,dx\le R|\partial\Sigma|-\int_\Sigma\frac{n-1}ne^{\frac{n-1}nu}\langle\nabla^\Sigma u,\nabla^\Sigma\varphi\rangle\,dx
\]
by a standard limiting procedure on $\eta$. Adding $\int_\Sigma e^{\frac{n-1}nu}R|H|^2\,dx$ to both sides and applying Young's inequality to the gradient term, we obtain
\begin{align*}
\int_\Sigma e^{\frac{n-1}nu}(\Delta^\Sigma_{\rm ac}\varphi+R|H|)\,dx&\le R\,\Bigl(|\partial\Sigma|+\int_\Sigma e^{\frac{n-1}nu}|H|\,dx\Bigr)\\&+\lambda^{1-n}\frac{(n-1)^n}{n^{2n}|B^n|^{\frac{n-1}n}}\int_\Sigma|\nabla^\Sigma u|^n\,dx\\&+\lambda(n-1)|B^n|^{\frac1n}\int_\Sigma e^u|\nabla^\Sigma\varphi|^{\frac n{n-1}}\,dx.
\end{align*}
Replacing the term $\Delta^\Sigma_{\rm ac}\varphi+R|H|$ using \eqref{equation:eu} and replacing the term $|\nabla^\Sigma\varphi|^{\frac n{n-1}}$ using $g(\nabla^\Sigma\varphi)^{-\frac1n}=|B^n|^{\frac1n}$, we obtain
\begin{align*}
\lambda\int_\Sigma e^u\Bigl(\frac n{g_{h_x}(\nabla^\Sigma\varphi)^{\frac1n}}-\frac{n-1}{g(\nabla^\Sigma\varphi)^{\frac1n}}\Bigr)\,dx&\le R\,\Bigl(|\partial\Sigma|+\int_\Sigma e^{\frac{n-1}nu}|H|\,dx\Bigr)\\&+\frac{\lambda^{1-n}(n-1)^n}{n^{2n}|B^n|^{\frac{n-1}n}}\int_\Sigma|\nabla^\Sigma u|^n\,dx\\&-\lambda(n-1)|B^n|^{\frac1n}\mathsf M_\Sigma.
\end{align*}
By \eqref{equation:gh-g}, the left-hand side is at least
\[
\lambda\int_\Sigma e^u\frac{k_{h_x}(\nabla^\Sigma\varphi)}{g_{h_x}(\nabla^\Sigma\varphi)}\,dx=\lambda^{1-n}\int_\Sigma\int_{\mathcal A_x}K(\Phi(x,v))\det Q_{x,v}\,dvdx=\lambda^{1-n}\mathsf M^K_R;
\]
here, the first equality uses the Monge--Amp\`{e}re equation~\eqref{equation:monge-ampere} and the identity
\[
\frac{k_{h_x}(\nabla^\Sigma\varphi)}{g_{h_x}(\nabla^\Sigma\varphi)}=\frac{\int_{\mathcal A_x}K(\Phi(x,v))\det Q_{x,v}\,dv}{\int_{\mathcal A_x}G(\Phi(x,v))\det Q_{x,v}\,dv},
\]
while the second one uses the change of variables formula \eqref{equation:change.of.variables}. In summary, 
\begin{align}
\nonumber\mathsf M^K_R&\le\Bigl(\frac{\mathsf M^G_R}{\mathsf M_\Sigma}\Bigr)^{\frac{n-1}n}R\,\Bigl(|\partial\Sigma|+\int_\Sigma e^{\frac{n-1}nu}|H|\,dx\Bigr)\\\label{equation:ot-ineq}&+\frac{(n-1)^n}{n^{2n}|B^n|^{\frac{n-1}n}}\int_\Sigma|\nabla^\Sigma u|^n\,dx-(n-1)|B^n|^{\frac1n}\mathsf M^G_R.
\end{align}
\subsection{Optimizing $R$}
By Lemma~\ref{lemma:M}, there exists a constant $c_{n,m}>0$ with 
\[
0<\mathsf M^G_R<1,\quad\Bigl\lvert\mathsf M^K_R-(n-1)|B^n|^{\frac1n}\log(R^{\frac n{n-1}}+1)\Bigr\rvert\le c_{n,m}.
\]
Choose $R>0$ so that 
\[
(n-1)|B^n|^{\frac1n}\log(R^{\frac n{n-1}}+1)=\frac{(n-1)^n}{n^{2n}|B^n|^{\frac{n-1}n}}\int_\Sigma|\nabla^\Sigma u|^n\,dx+c_{n,m}+1.
\]
Then, by \eqref{equation:ot-ineq},
\[
1\le\Bigl(\frac{\mathsf M^G_R}{\mathsf M_\Sigma}\Bigr)^{\frac{n-1}n}R\,\Bigl(|\partial\Sigma|+\int_\Sigma e^{\frac{n-1}nu}|H|\,dx\Bigr).
\]
It follows that 
\begin{align*}
\log\mathsf M_\Sigma&\le\frac{(n-1)^{n-1}}{n^{2n}|B^n|}\int_\Sigma|\nabla^\Sigma u|^n\,dx\\&+\frac n{n-1}\log\Bigl(|\partial\Sigma|+\int_\Sigma e^{\frac{n-1}nu}|H|\,dx\Bigr)+c_{n,m}'
\end{align*}
for some constant $c_{n,m}'>0$. This completes the proof of Theorem~\ref{theorem:main}.

\end{document}